\documentclass[12pt,reqno]{amsart}
\usepackage{CJKutf8}
\usepackage[T1]{fontenc}
\usepackage[utf8]{inputenc}
\usepackage{lmodern,amsmath,amssymb}
\usepackage[hidelinks]{hyperref}
\calclayout
\newcommand{\N}{\mathbb N}
\newcommand{\Z}{\mathbb Z}
\newcommand{\C}{\mathbb C}
\newcommand{\F}{\mathbb F}

\newcommand{\T}{\mathbb T}
\newcommand{\U}{\mathcal U}

\newcommand{\norm}[1]{\left\lVert#1\right\rVert}
\newcommand{\nt}[1]{\left\lVert#1\right\rVert_2}
\newcommand{\hatx}[1]{\widehat{#1}}

\DeclareMathOperator{\Ad}{Ad}
\DeclareMathOperator{\Emb}{Emb}
\newtheorem{theorem}{Theorem}[section]
\newtheorem{proposition}[theorem]{Proposition}
\newtheorem{corollary}[theorem]{Corollary}
\newtheorem{lemma}[theorem]{Lemma}
\newtheorem{definition}[theorem]{Definition}
\newtheorem{remark}[theorem]{Remark}
\numberwithin{equation}{section}

\newcommand{\introthmnumber}{}
\newtheorem*{introthmaux}{Theorem~\introthmnumber}

\newenvironment{introtheorem}[1]
  {\renewcommand{\introthmnumber}{\ref{#1}}%
   \begin{introthmaux}}
  {\end{introthmaux}}

\newtheorem*{introcoraux}{Corollary~\introthmnumber}

\newenvironment{introcorollary}[1]
  {\renewcommand{\introthmnumber}{\ref{#1}}%
   \begin{introcoraux}}
  {\end{introcoraux}}

\makeatletter
\@ifundefined{subjclassname@2020}{%
  \@namedef{subjclassname@2020}{%
    \textup{2020} Mathematics Subject Classification}%
}{}
\makeatother

\numberwithin{equation}{section}

\title[Solidity and ultrapowers of tracial von Neumann algebras]{Solidity and ultrapowers of tracial von Neumann algebras}
\author{Xinyan Cao}
\address{School of Mathematical Sciences, Dalian University of Technology, Dalian, Liaoning, 116024, China}
\email{xinyancao@dlut.edu.cn}

\begin{document}
\begin{abstract}
In this paper, we first prove that a type $\mathrm{II}_1$ factor is solid if and only if it is $\omega$-solid for any free ultrafilter $\omega$ on $\N$. We also prove that semisolidity and $\omega$-semisolidity are equivalent for tracial von Neumann algebras. Among $\mathrm{II}_1$ factors with separable predual, we show that unitary orbits of embeddings of nonamenable factors into
solid factors are closed in the pointwise $\|\cdot\|_2$-topology and that every unital nonamenable subfactor of a solid factor has weak spectral gap. Finally, we construct a non-solid type $\mathrm{II}_1$ factor $M$ such that for every nonzero projection $p\in M$, each irreducible nonamenable subfactor of $pMp$ remains irreducible in $(pMp)^\omega$.  
\end{abstract}
\maketitle
\section{Introduction}\label{sec:introduction}

Recall that a von Neumann algebra is said to be \emph{diffuse} if it does not contain a minimal projection. A finite von Neumann algebra $M$ is \emph{solid} if for any diffuse von Neumann subalgebra $A$ in $M$, the relative commutant $A'\cap M$ is amenable. Ozawa \cite{O04} introduced it and proved that the group von Neumann algebras of hyperbolic groups are solid. Let $\omega$ be a free ultrafilter on $\mathbb N$. Houdayer and Raum \cite{HR} introduced the corresponding ultrapower notion, called $\omega$-solidity. A diffuse von Neumann algebra $M$ is \emph{$\omega$-solid} if for every von Neumann subalgebra $Q \subset M$ with expectation whose relative commutant $Q'\cap M^\omega$ is diffuse, then $Q$ is amenable. Houdayer and Raum~\cite[Theorem~A]{HR} proved that any von Neumann algebra with separable predual satisfying property (AO) is $\omega$-solid. In addition, they mentioned in \cite[Introduction]{HR} that $\omega$-solidity implies solidity and noted that the converse was open. Kunnawalkam Elayavalli later recorded the question which asks whether solidity and $\omega$-solidity are equivalent for type $\rm II_1$ factors \cite[Problem~44]{KE}.

Ozawa~\cite[Definition 1.1]{O06} introduced semisolidity for finite von Neumann algebras when he worked on a Kurosh-type theorem. A finite von Neumann algebra $M$ is \emph{semisolid} if $Q'\cap M$ is amenable for every unital type $\rm II_1$ von Neumann subalgebra $Q\subset M$. Following \cite{HR,O06}, Houdayer and Isono \cite{HI} introduced the corresponding ultrapower notion, called $\omega$-semisolidity. A von Neumann algebra $M$ is said to be \emph{$\omega$-semisolid} if for any von Neumann subalgebra $N \subset  M$ with expectation such that the relative commutant $N'\cap M^\omega$ has no type I direct summand, we have $N$ is amenable. Since every type $\mathrm{II}_1$ von Neumann algebra is diffuse, every solid von Neumann algebra is semisolid.

In this paper, we first establish the equivalence of solidity and $\omega$-solidity for type $\rm II_1$ factors. This answers \cite[Introduction]{HR} and \cite[Problem 44]{KE} affirmatively.

\begin{introtheorem}{thm:factor}
Let $M$ be a type $\rm II_1$ factor and let $\omega$ be a free ultrafilter on $\N$. Then $M$ is solid if and only if it is $\omega$-solid. In particular, $\omega$-solidity is independent of the choice of free ultrafilter.
\end{introtheorem}

In order to prove Theorem~\ref{thm:factor}, we first show that an irreducible nonamenable subfactor of a solid type $\rm II_1$ factor with separable predual remains irreducible in the tracial ultrapower of the ambient factor.
\begin{introtheorem}{thm:irreducible}
Let $M$ be a solid type $\rm II_1$ factor with separable predual and let $P\subset M$ be an irreducible nonamenable subfactor. Then $P'\cap M^\omega=\C1.$
\end{introtheorem}

For type $\rm II_1$ factors with separable predual, the following statement was communicated by Popa to Ozawa and recorded in \cite[Proposition 7]{O04}. As a consequence of Theorem~\ref{thm:factor}, we obtain the stated conclusion in \cite[Proposition 7]{O04} without the assumption of separable predual.

\begin{introcorollary}{cor:popa}
Let $M$ be a type $\rm II_1$ factor and let $\omega$ be a free ultrafilter on $\N$. Suppose that $N_0\subset M$ is nonamenable and $N_0'\cap M^\omega$ is diffuse. Then there is a nonamenable $N_1\subset M$ such that $N_1'\cap M$ is diffuse.
\end{introcorollary}

By Theorem~\ref{thm:factor}, we give the closedness property of unitary orbits of embeddings into solid type $\mathrm{II}_1$ factor. Let $\Emb_\tau(P,M)$ denote the set of all normal unital injective $*$-homomorphisms $\pi:P\to M$ satisfying $\tau_M\circ\pi=\tau_P$.

\begin{introcorollary}{cor:orbits}
Let $M$ and $P$ be type $\mathrm{II}_1$ factors with separable predual.
\begin{enumerate}
\renewcommand{\labelenumi}{(\roman{enumi})}
\item If $M$ is solid and $P$ is nonamenable, then every unitary orbit
in $\Emb_\tau(P,M)$ is closed. Equivalently, if
$\pi,\rho\in\Emb_\tau(P,M)$ and $(u_n)\subset\mathcal U(M)$ satisfy
\[
 \lim_{n\to\infty}\|u_n\pi(x)u_n^*-\rho(x)\|_2=0\qquad(x\in P),
\]
then $\rho=\Ad(u)\circ\pi$ for some $u\in\mathcal U(M)$.
\item If $P$ is amenable, then every unitary orbit in
$\Emb_\tau(P,M)$ is dense and none is closed.
\end{enumerate}
\end{introcorollary}

At the same time, we also show that every unital nonamenable subfactor of a solid type $\mathrm{II}_1$ factor with separable predual has weak spectral gap.
\begin{introcorollary}{cor:gap}
Let $M$ be a solid type $\mathrm{II}_1$ factor with separable predual
and let $P\subset M$ be a unital nonamenable subfactor.
Then $P$ has weak spectral gap in $M$.
\end{introcorollary}

The following Theorem~\ref{thm:semi} proves the corresponding equivalence for semisolidity and $\omega$-semisolidity.
\begin{introtheorem}{thm:semi}
Let $(M, \tau)$ be a tracial von Neumann algebra. Then $M$ is semisolid if and only if it is $\omega$-semisolid. In particular, $\omega$-semisolidity is independent of the choice of free ultrafilter.
\end{introtheorem}

The paper is organized as follows. In section~\ref{sec:prelim}, we introduce some notations and develop the ultrapower and approximation tools. In section~\ref{sec:solid}, we prove the equivalence of solidity and $\omega$-solidity for type $\mathrm{II}_1$ factors. In particular, $\omega$-solidity is independent of the choice of free ultrafilter. As consequences, we obtain the statement was communicated by Popa to Ozawa and recorded in \cite[Proposition 7]{O04}, the closedness property of unitary orbits of embeddings into solid type $\mathrm{II}_1$ factor and every unital nonamenable subfactor of a solid type $\mathrm{II}_1$ factor with separable predual has weak spectral gap. Finally, we construct a non-solid type $\mathrm{II}_1$ factor $M$ such that for every nonzero projection $p\in M$, each irreducible nonamenable subfactor of $pMp$ remains irreducible in $(pMp)^\omega$. In section~\ref{sec:semi}, we establish the equivalence for semisolidity and $\omega$-semisolidity for tracial von Neumann algebras. 

\section{Preliminaries and auxiliary results}\label{sec:prelim}
Let $(M,\tau)$ be a tracial von Neumann algebra. We write
\[
 \nt{x}=\tau(x^*x)^{1/2},\qquad(M)_1=\{x\in M:\norm{x}\leq1\},
\]
and $\U(M)$ for the unitary group of $M$. Let $A\subset M$ be a von Neumann subalgebra and let $E_A:M\to A$ denote the trace-preserving conditional expectation onto $A$. Let $\omega$ be a free ultrafilter on $\N$. Then
\[
 M^\omega=\ell^\infty(\N,M)/\{(x_n):\lim_{n\to\omega}\nt{x_n}=0\},
\]
and
\[\tau_\omega((x_n)_\omega)=\lim_{n\to\omega}\tau(x_n).\]
We identify $M$ with its diagonal copy in $M^\omega$ and let $\hatx{x}$ denote the diagonal image of $x\in M$ in $M^\omega$. Let $\mathcal{R}$ be the hyperfinite $\mathrm{II}_1$ factor. 

A unitary $u\in M$ is called a Haar unitary if $\tau(u^r)=0$ for every $r\in\Z\setminus\{0\}$. Note that this is equivalent to the spectral distribution of $u$ with respect to $\tau$ be the normalized Haar measure on $\T$. If $M$ is diffuse, then it contains a Haar unitary. Indeed, by recursively splitting each projection into two orthogonal projections of equal trace, we obtain partitions of the identity $(p_{n,k})_{k=0}^{2^n-1}$ such that
\[\tau(p_{n,k})=2^{-n},\qquad p_{n,k}=p_{n+1,2k}+p_{n+1,2k+1}.\]
Note that the abelian von Neumann algebra generated by these projections is trace-preservingly isomorphic to $L^\infty([0,1],dt)$, with $p_{n,k}$ corresponding to the characteristic function of the dyadic interval $[k2^{-n},(k+1)2^{-n})$. The unitary $u$ corresponding to the function $t\mapsto e^{2\pi it}$, then we have
\[\tau(u^r)=\int_0^1e^{2\pi irt}\,dt=0\qquad(r\in\Z\setminus\{0\}).\]

The following results are easily obtained. For completeness, we include detailed proofs.

\begin{proposition}\label{eMe i ii}
\emph{\text{(i)}} Let $M$ be a solid type $\rm II_1$ factor. If $e\in M$ is a nonzero projection, then $eMe$ is solid. 

\emph{\text{(ii)}} Let $(M,\tau)$ be a tracial von Neumann algebra and let $P\subset M$ be a unital von Neumann subalgebra. If $e\in P'\cap M$ is a nonzero projection, then
\begin{equation}\label{eq:cornercommutant}
 (Pe)'\cap(eMe)^\omega=e(P'\cap M^\omega)e.
\end{equation}
\end{proposition}
\begin{proof}
\text{(i)} The case $e=1$ is immediate, so we assume that $e\ne1$. Let $A\subset eMe$ be a diffuse von Neumann subalgebra with unit $e$. Since $(1-e)M(1-e)$ is a type $\rm II_1$ factor, it contains a diffuse abelian von Neumann subalgebra $B$ with unit $1-e$. Thus $A\oplus B$ is a unital diffuse von Neumann subalgebra of $M$. Since $M$ is solid, we have $(A\oplus B)'\cap M$ is amenable. Since $e\in Z(A\oplus B)$, every element of $(A\oplus B)'\cap M$ commutes with $e$. Moreover, every element of $eMe$ annihilates $B$ on both sides. It follows that
\[e\bigl((A\oplus B)'\cap M\bigr)e=A'\cap eMe.\]
Hence $A'\cap eMe$ is a corner of an amenable von Neumann algebra and is therefore amenable. This proves that $eMe$ is solid.

\text{(ii)} Let $\tau_e=\tau(e)^{-1}\tau|_{eMe}$ be the normalized trace on $eMe$. For any $a\in eMe$, we have
\[\|a\|_{2,\tau_e}=\tau(e)^{-1/2}\|a\|_{2,\tau}\]
and therefore the coordinatewise inclusion identifies $(eMe)^\omega$ with $eM^\omega e$. Indeed, every element $e(x_n)_\omega e$ of $eM^\omega e$
is represented by the bounded sequence $(ex_ne)_n$ in $eMe$. For $y\in eM^\omega e$ and $x\in P$, since $ey=ye=y$ and $ex=xe$, we have
\[y(xe)=yx,\quad(xe)y=xy.\]
 Thus $y$ commutes with $Pe$ if and only if it commutes with $P$. Since $e\in P'\cap M^\omega$, we have
\[(Pe)'\cap(eMe)^\omega=(P'\cap M^\omega)\cap eM^\omega e=e(P'\cap M^\omega)e.\]
\end{proof}

\begin{proposition}\label{prop:doublecommutant}
Let $(M,\tau)$ be a tracial von Neumann algebra and $P\subset M$ a von Neumann subalgebra with separable predual. Let
\[K=P'\cap M^\omega,\quad D=K'\cap M^\omega\quad\text{and}\quad Q=K'\cap M.\]
Then $D\subset Q^\omega$. In particular, $Z(K)\subset Q'\cap Q^\omega$.
\end{proposition}
\begin{proof}
Since $D=K'\cap M^\omega$ is a von Neumann subalgebra of the tracial von Neumann algebra $(M^\omega,\tau_\omega)$, there is a unique $\tau_\omega$-preserving conditional expectation $E_D:M^\omega\to D$. Let $a=(a_n)_\omega\in D$ with $\sup_n\norm{a_n}<\infty$ and let $d_n=E_D(\hatx{a_n})$. We first prove that
\begin{equation}\label{eq:doubleapprox}\lim_{n\to\omega}\nt{\hatx{a_n}-d_n}=0.\end{equation}
For the inclusion $K\subset M^\omega$, by \cite[Lemma 3.6.5(ii)]{SS} with $\epsilon=1/n$, there is a unitary $u^{(n)}\in K$ such that
\[\sqrt2\nt{\hatx{a_n}-d_n}\leq\nt{[\hatx{a_n},u^{(n)}]}+\frac1n.\]
Since $P$ has separable predual, choose a $\norm{\cdot}_2$-dense sequence $(x_i)_{i\geq1}$ in $(P)_1$, and write $u^{(n)}=(u_j^{(n)})_\omega$ with $u_j^{(n)}\in\U(M)$. For fixed $n$, the unitary $u^{(n)}$ commutes with $x_1,\ldots,x_n$ and
\[\lim_{j\to\omega}\nt{[a_n,u_j^{(n)}]}=\nt{[\hatx{a_n},u^{(n)}]}.\]
Thus we may choose an index $j(n)$ such that $b_n=u_{j(n)}^{(n)}$ satisfies
\begin{equation}\label{eq:doublecommutator}\max_{1\leq i\leq n}\nt{[x_i,b_n]}<\frac1n\end{equation}
and
\begin{equation}\label{eq:doubleestimate}\sqrt2\,\nt{\hatx{a_n}-d_n}\leq\nt{[a_n,b_n]}+\frac2n.\end{equation}
By the inequality \eqref{eq:doublecommutator} and the density of $(x_i)$, we have $b=(b_n)_\omega\in P'\cap M^\omega=K$. Since $a\in D$, we have $ab=ba$ and then $\lim_{n\to\omega}\nt{[a_n,b_n]}=0$. By the inequality \eqref{eq:doubleestimate}, we get equality \eqref{eq:doubleapprox}. Let $E:M^\omega\to M$ be the trace-preserving conditional expectation onto the diagonal copy of $M$.
We claim that $E(D)\subset Q$. For every $y\in M$, we have
\begin{equation}\label{eq:weakexpectation}
 \lim_{n\to\omega}\tau(y^*a_n)=\tau_\omega(\hatx y^*a)=\tau(E(\hatx y^*a))=\tau(y^*E(a)).
\end{equation}
Since $\sup_n\nt{a_n}\leq\sup_n\norm{a_n}<\infty$ and $M$ is dense in $L^2(M,\tau)$, by the Cauchy--Schwarz inequality and equality \eqref{eq:weakexpectation}, we have
\[\lim_{n\to\omega}\langle a_n,y\rangle=\langle E(a),y\rangle\]
for every $y\in L^2(M,\tau)$. Thus $a_n$ converges weakly along $\omega$ to $E(a)$ in $L^2(M,\tau)$. Under the diagonal embedding, we have that $\hatx{a_n}$ converges weakly along $\omega$ to $\hatx{E(a)}$ in $L^2(M^\omega,\tau_\omega)$. By equality \eqref{eq:doubleapprox}, $(d_n)$ also has the same weak limit along $\omega$. Since $d_n\in D$ and $L^2(D)$ is weakly closed, we obtain
\[\hatx{E(a)}\in L^2(D)\cap M^\omega=D.\]
Thus $E(a)\in D\cap M=Q$. Since $a\in D$ was arbitrary, this proves $E(D)\subset Q$. Let $q_n=E(d_n)$. Then $q_n\in Q$ and $\norm{q_n}\leq\norm{d_n}\leq\norm{a_n}$. By equality \eqref{eq:doubleapprox}, we have
\[\nt{a_n-q_n}=\nt{E(\hatx{a_n}-d_n)}\leq\nt{\hatx{a_n}-d_n}\xrightarrow[n\to\omega]{}0.\]
Then $a=(q_n)_\omega\in Q^\omega$. Since $a\in D$ was arbitrary, we also have $D\subset Q^\omega$. Finally, if $z\in Z(K)$, then $z\in K'\cap M^\omega=D\subset Q^\omega$. Since $z\in K$ and $Q=K'\cap M$, $zQ=Qz$. Therefore $z\in Q'\cap Q^\omega$.
\end{proof}

\begin{lemma}\label{lem:haar-conjugacy}
Let $(M,\tau)$ be a tracial von Neumann algebra, $P\subset M$ be a unital von Neumann subalgebra and let $\omega$ be a free ultrafilter on $\mathbb N$.
Suppose that $P'\cap M^\omega$ is a factor.
Let $(u_n)_{n\geq1}\subset\mathcal U(M)$ satisfy
\[
\lim_{n\to\infty}\|[u_n,x]\|_2=0
\qquad(x\in P)
\]
and
\[
\lim_{n\to\infty}\tau(u_n^r)=0
\qquad(r\in\mathbb Z\setminus\{0\}).
\]
Then for every nonempty finite subset $F\subset P$ and every $\epsilon>0$, there exists $N\geq1$ such that, for all $m,n\geq N$, there is
$w\in\mathcal U(M)$ satisfying
\begin{equation}\label{eq:haar2}
 \max_{x\in F}\nt{[w,x]}<\epsilon\quad\text{and}\quad\nt{wu_mw^*-u_n}<\epsilon.
\end{equation}
\end{lemma}
\begin{proof}
Let $K=P'\cap M^\omega$. Suppose that the conclusion is false for some nonempty
finite subset $F\subset P$ and some $\varepsilon>0$. Then for each $j\geq1$, there exist $m_j,n_j\geq j$ such that no unitary in $M$ satisfies inequalities in (\ref{eq:haar2}). By the assumptions, $U=(u_{m_j})_\omega$ and $V=(u_{n_j})_\omega$ are Haar unitaries in $K$. Partition $\T$ into $d$ half-open arcs $I_1,\ldots,I_d$ of equal length, each of diameter
less than $\epsilon/4$ and put
\[
p_s=1_{I_s}(U),\quad q_s=1_{I_s}(V),
\quad(1\leq s\leq d).
\]
Since $U$ and $V$ are Haar unitaries, then
\[\tau_\omega(p_s)=\tau_\omega(q_s)=\frac1d\]
for every $s$. Since $K$ is a finite factor, there is a partial isometry $a_s\in K$ such that $a_s^*a_s=p_s$ and $a_sa_s^*=q_s$. Let $W=\sum_{s=1}^da_s$. Then $W$ is a unitary in $K$ satisfying $Wp_sW^*=q_s$ for every $s$. Choose $\lambda_s\in I_s$. By the spectral theorem, we obtain
\[\|WUW^*-V\|_2\leq\norm{U-\sum_{s=1}^d\lambda_sp_s}+
\norm{V-\sum_{s=1}^d\lambda_sq_s}<\epsilon/2.\]
Write $W=(w_j)_\omega$ with $w_j\in\mathcal U(M)$. Since $W\in P'\cap M^\omega$ and $F$ is finite, then
\[
\lim_{j\to\omega}
\max_{x\in F}\|[w_j,x]\|_2=0.
\]
Moreover,
\[
\lim_{j\to\omega}
\|w_ju_{m_j}w_j^*-u_{n_j}\|_2
=\|WUW^*-V\|_2<\varepsilon/2.
\]
Therefore, for some $j$, the unitary $w_j$ satisfies inequalities in (\ref{eq:haar2}) for the pair $(m_j,n_j)$. This contradicts the choice of $m_j$ and $n_j$.
\end{proof}

\begin{proposition}\label{prop:haar}
Let $M$ be a finite factor and $P\subset M$ be a subfactor with separable predual. If $K=P'\cap M^\omega$ is a diffuse factor, then there exist a normal trace-preserving embedding $\pi:P\to M$ and a Haar unitary $h\in\pi(P)'\cap M$.
\end{proposition}
\begin{proof}
Since $P$ has separable predual, we may choose a $\norm{\cdot}_2$-dense sequence $(x_i)_{i\geq1}$ in $(P)_1$. Since $K=P'\cap M^\omega$ is diffuse, there exists a Haar unitary $U\in K$. Write $U=e^{iH}$ for some selfadjoint operator $H\in K$ and represent $H=(H_j)_\omega$ by a bounded sequence of selfadjoint elements $H_j\in M$. Let $s_j=e^{iH_j}$. Then $s_j\in\U(M)$ for every $j$ and $U=(s_j)_\omega$. Since $U$ commutes with $P$ and $\tau_\omega(U^r)=0$ for every nonzero integer $r$, we may choose strictly increasing indices $j(n)$ such that $u_n=s_{j(n)}$ satisfies
\[\max_{1\leq i\leq n}\nt{[u_n,x_i]}<2^{-n},\quad\max_{1\leq r\leq n}|\tau(u_n^r)|<2^{-n}.\]
By the density of $(x_i)_{i\geq1}$ and $\tau(u_n^{-r})=\overline{\tau(u_n^r)}$, we have
\begin{equation}\label{eq:haar1}
\begin{aligned}
 &\lim_{n\to\infty}\nt{[u_n,x]}=0&& (x\in P),\\
 &\lim_{n\to\infty}\tau(u_n^r)=0&& (r\in\Z\setminus\{0\}).
\end{aligned}
\end{equation}
By Lemma~\ref{lem:haar-conjugacy}, for any $k\geq1$, there exists $N_k\geq 1$ such that for any $m,n\geq N_k$, there is a unitary $w\in\U(M)$ with
\begin{equation}\label{eq:haar3}
 \max_{1\leq i\leq k}\|[w,x_i]\|_2<2^{-k}\quad\text{and}\quad\nt{wu_mw^*-u_n}<2^{-k}.
\end{equation}
 Choose strictly increasing indices $n_k$ with $n_k\geq N_k$. Applying $(m,n)=(n_{k+1},n_k)$ to inequality (\ref{eq:haar3}), there is a corresponding unitary $w_k\in\U(M)$. Define
\[v_1=1,\quad v_{k+1}=v_kw_k,\quad h_k=v_ku_{n_k}v_k^*.\]
For each $k\geq1$, define $\pi_k:P\to M$ by
\[\pi_k(x)=v_kxv_k^*\quad\text{for every }x\in P.\]
Combining inequality~(\ref{eq:haar3}), we have
\[
 \|h_{k+1}-h_k\|_2=\|v_kw_ku_{n_{k+1}}w_k^*v_k^*-v_ku_{n_k}v_k^*\|_2
 =\|w_ku_{n_{k+1}}w_k^*-u_{n_k}\|_2<2^{-k}
 \]
and
\[ 
\|\pi_{k+1}(x_i)-\pi_k(x_i)\|_2=\|[w_k,x_i]\|_2<2^{-k},\quad(1\leq i\leq k).
\]
Since $\sum_{k\geq1}2^{-k}<\infty$, the sequence $(h_k)_k$ is Cauchy in $L^2(M)$. Likewise, $(\pi_k(x_i))_k$ is a Cauchy sequence in $L^2(M)$ for each fixed $i$. Next, we show that $(\pi_k(x))_k$ is Cauchy in $L^2(M)$ for every $x\in P$. Let $x\in(P)_1$ and $\epsilon>0$. Choose $i$ such that $\nt{x-x_i}<\epsilon/4$. Since $(\pi_k(x_i))_k$ is Cauchy, there exists $N$ such that, for $m,k\geq N$, $\nt{\pi_m(x_i)-\pi_k(x_i)}<\epsilon/2$. For such $m$ and $k$, we have
\[
\begin{aligned}
 \nt{\pi_m(x)-\pi_k(x)}&\leq\nt{\pi_m(x)-\pi_m(x_i)}+\nt{\pi_m(x_i)-\pi_k(x_i)}
 +\nt{\pi_k(x_i)-\pi_k(x)}\\
 &=2\nt{x-x_i}+\nt{\pi_m(x_i)-\pi_k(x_i)}<\epsilon.
\end{aligned}
\]
Thus $(\pi_k(x))_{k\geq1}$ is Cauchy for every $x\in(P)_1$. For any nonzero $x\in P$, applying this argument to $x/\|x\|$, we have the same conclusion. Define
\[
h=\lim_{k\to\infty}h_k,\quad\pi(x)=\lim_{k\to\infty}\pi_k(x)\quad(x\in P)
\]
in $L^2(M)$. Since $\|h_k\|=1$ and $\|\pi_k(x)\|=\|x\|$ for every $k$ and $x\in P$, by the $\|\cdot\|_2$-norm completeness of $(M)_1$, we have $h\in M$ and $\pi(x)\in M$ with $\|h\|\leq1$ and $\|\pi(x)\|\leq\|x\|$. By the definition of $h_k$, $h_k^*h_k=h_kh_k^*=1$. Taking the limit to $k$, we obtain $h^*h=hh^*=1$.
It follows that $h$ is unitary. Likewise, for all $x,y\in P$, we have
\[
\begin{aligned}
 \pi(xy)&=\lim_{k\to\infty}\pi_k(x)\pi_k(y)=\pi(x)\pi(y),\\
 \pi(x^*)&=\lim_{k\to\infty}\pi_k(x)^*=\pi(x)^*.
\end{aligned}
\]
Thus $\pi:P\to M$ is a unital $*$-homomorphism. For every $x\in P$, since $|\tau(a)|\leq\nt{a}$, then
\[\tau(\pi(x))=\lim_{k\to\infty}\tau(v_kxv_k^*)=\tau(x).\]
Consequently,
\[\|\pi(x)\|_2^2=\tau(\pi(x^*x))=\tau(x^*x)=\|x\|_2^2,\]
so $\pi$ is injective. To prove that $\pi$ is normal, let $0\leq x_\alpha\uparrow x$ in $P$ and set $y=\sup_\alpha\pi(x_\alpha)$. Then $y\leq\pi(x)$, by the normality of $\tau$, we have
\[\tau(y)=\sup_\alpha\tau(\pi(x_\alpha))=\sup_\alpha\tau(x_\alpha)=\tau(x)=\tau(\pi(x)).\]
Since $\pi(x)-y\geq0$ and $\tau$ is faithful, $y=\pi(x)$. Thus $\pi$ is normal. Finally, for every $r\in\Z\setminus\{0\}$ and by equality (\ref{eq:haar1}), we have
\[\tau(h^r)=\lim_{k\to\infty}\tau(h_k^r)=\lim_{k\to\infty}\tau(u_{n_k}^r)=0.\]
Then $h$ is a Haar unitary. For every $x\in P$, we also have
\[\|[h,\pi(x)]\|_2=\lim_{k\to\infty}\|[h_k,\pi_k(x)]\|_2=\lim_{k\to\infty}\|[u_{n_k},x]\|_2=0.\]
Therefore $h\in\pi(P)'\cap M$.
\end{proof}

\section{Solid and $\omega$-solid type $\rm II_1$ factors}\label{sec:solid}
In this section, we first show that an irreducible nonamenable subfactor of a solid type $\rm II_1$ factor with separable predual remains irreducible in the tracial ultrapower of the ambient factor. Does this property characterize solidity among type $\mathrm{II}_1$ factors with separable predual? Recall that a subfactor $P\subset M$ is irreducible if $P'\cap M=\C1$.
\begin{theorem}\label{thm:irreducible}
Let $M$ be a solid type $\rm II_1$ factor with separable predual and let $P\subset M$ be an irreducible nonamenable subfactor. Then $P'\cap M^\omega=\C1$.
\end{theorem}
\begin{proof}
Let $K=P'\cap M^\omega$ and $Q=K'\cap M$. Since every element of $K$ commutes with $P$, we have $P\subset Q\subset M$. Since $P\subset M$ is irreducible, then $Z(Q)\subset P'\cap M=\C1$, so $Q$ is a factor. Since $Q$ is tracial, then there is a trace-preserving conditional expectation from $Q$ onto $P$. If $Q$ is amenable, then $P$ also is amenable, contrary to the hypothesis. Therefore, $Q$ is nonamenable. To see that $Q$ is solid, let $A\subset Q$ be a diffuse von Neumann subalgebra. Since $A\subset M$ and $M$ is solid, $A'\cap M$ is amenable. The trace-preserving conditional expectation $E_Q:M\to Q$ is $A$-bimodular, so it restricts to a conditional expectation from $A'\cap M$ onto $A'\cap Q$. Thus $A'\cap Q$ is amenable. Since $A$ was arbitrary, $Q$ is solid. By \cite[Proposition 2.7]{KEP}, $Q$ is non-Gamma. Since $Q$ is a non-Gamma type $\rm II_1$ factor with separable predual, we have $Q'\cap Q^\omega=\mathbb C1$
(see also \cite[Corollary 2.6]{HR}). By Proposition~\ref{prop:doublecommutant}, we have $Z(K)\subset Q'\cap Q^\omega=\C1$. Thus $K$ is a finite factor. If $K$ is diffuse, by Proposition~\ref{prop:haar}, there exist a Haar unitary $h\in M$ and a normal trace-preserving embedding $\pi:P\to W^*(h)'\cap M$. Since $W^*(h)$ is diffuse and $M$ is solid, $W^*(h)'\cap M$ is amenable. Since $\pi(P)$ is a von Neumann subalgebra of $W^*(h)'\cap M$, it is amenable as well. This contradicts with $P$ nonamenable. Hence $K$ is a finite dimensional factor. By \cite[Theorem 2.3]{HR}, if $z\in Z(K)$ is the largest central projection such that $Kz$ is discrete, then $Kz=(P'\cap M)z$. Since $K$ is finite-dimensional, $K$ itself is discrete, so $z=1$. Thus $P'\cap M^\omega=K=P'\cap M=\C1$.
\end{proof}

Assume that $M$ is $\omega$-solid. Let $B\subset M$ be a diffuse von Neumann subalgebra and $A=B'\cap M$. Then $B\subset A'\cap M \subset A'\cap M^\omega$. Since $B$ is diffuse, $A'\cap M^\omega$ is diffuse. Since $M$ is $\omega$-solid, we have that $A=B'\cap M$ is amenable. It follows that $M$ is solid. Therefore, in the subsequent proof, we only need to prove that solid implies $\omega$-solid.

\begin{lemma}\label{thm: separable factor}
Let $M$ be a type $\rm II_1$ factor with separable predual and let $\omega$ be a free ultrafilter on $\N$. Then $M$ is solid if and only if $M$ is $\omega$-solid.
\end{lemma}
\begin{proof}
Suppose that $M$ is solid with separable predual and that is not $\omega$-solid. That is, there is a nonamenable $A\subset M$ with $A'\cap M^\omega$ diffuse. Let $(p_i)_{i\in I}$ be the family of all minimal projections in $Z(A)$ and let $z=1-\sum_{i\in I}p_i$. If $z\ne0$, then $Z(A)z$ is a diffuse von Neumann subalgebra of $zMz$. By Proposition~\ref{eMe i ii}(i), $zMz$ is solid and so $(Z(A)z)'\cap zMz$ is amenable. As $Z(A)z$ is the center of $Az$, we have
\[Az\subset(Z(A)z)'\cap zMz.\]
The trace-preserving conditional expectation from $zMz$ onto $Az$ restricts to a conditional expectation from $(Z(A)z)'\cap zMz$ onto $Az$, then $Az$ is amenable. For each $i\in I$, we have
\[Z(Ap_i)=Z(A)p_i=\C p_i,\]
and so $Ap_i$ is a factor. Since
\[A=Az\oplus\bigoplus_{i\in I}Ap_i\]
is nonamenable and direct sums of amenable von Neumann algebras are amenable, then, for some $i\in I$, we have $Ap_i$ is nonamenable. Fix such an $i$, let $p=p_i$ and $P=Ap$. Since $p\in Z(A)\subset A'\cap M$, by Proposition~\ref{eMe i ii}(ii), we have
\[P'\cap(pMp)^\omega=p(A'\cap M^\omega)p\]
is diffuse. Let $B=P'\cap pMp$. Assume that $B$ is diffuse. Since $pMp$ is solid, then $B'\cap pMp$ is amenable. Since $P\subset B'\cap pMp$ and this inclusion admits a trace-preserving conditional expectation, then $P$ is amenable, a contradiction. Thus $B$ contains a minimal projection $e$. Since $e\in P'\cap pMp$, the map $x\mapsto xe$ is a nonzero normal $*$-homomorphism from the factor $P$ onto $Pe$. This map is faithful, then $Pe$ is a nonamenable factor. Moreover,
\[(Pe)'\cap eMe=e(P'\cap pMp)e=eBe=\C e.\]
Thus $Pe\subset eMe$ is irreducible. In particular, $eMe$ is a factor, and since it contains $Pe$, it is of type $\rm II_1$ factor. Since $eMe$ is solid and has separable predual, by Theorem~\ref{thm:irreducible}, we have
\begin{equation}\label{eq:irreduciblecorner}(Pe)'\cap(eMe)^\omega=\C e.\end{equation}
On the other hand, applying Proposition~\ref{eMe i ii}(ii) to $P\subset pMp$ and $e\in P'\cap pMp$, we obtain
\[(Pe)'\cap(eMe)^\omega=e\bigl(P'\cap(pMp)^\omega\bigr)e.\]
Since $e\bigl(P'\cap(pMp)^\omega\bigr)e$ is diffuse, $(Pe)'\cap(eMe)^\omega$ is also diffuse. This contradicts \eqref{eq:irreduciblecorner}.
\end{proof}

\begin{theorem}\label{thm:factor}
Let $M$ be a type $\rm II_1$ factor and let $\omega$ be a free ultrafilter on $\N$. Then $M$ is solid if and only if $M$ is $\omega$-solid.
\end{theorem}
\begin{proof}
Suppose that $M$ is solid but not $\omega$-solid. Then there exists a nonamenable von Neumann subalgebra $A\subset M$ such that $A'\cap M^\omega$ is diffuse. We first claim that there is a finitely generated nonamenable von Neumann subalgebra $A_0\subset A$. Indeed, on the contrary, suppose that $A_F=W^*(F)$ is amenable for every finite subset $F\subset A$.  Fix finite subsets $F\subset A$ and $\Phi\subset A_*$, and let $\epsilon>0$. Since $A_F$ is amenable and hence semidiscrete, there exist $d\geq1$ and unital normal completely positive maps
\[\varphi:A_F\to M_d(\C),\quad\psi:M_d(\C)\to A_F\]
such that
\[\bigl|\eta\bigl(\psi(\varphi(x))-x\bigr)\bigr|<\epsilon\quad(x\in F,\eta\in\Phi),\]
where each $\eta$ is restricted to $A_F$. Let $E_{A_F}:A\to A_F$ be the trace-preserving conditional expectation and let $\iota_F:A_F\hookrightarrow A$ be the inclusion. Let
\[\widetilde\varphi=\varphi\circ E_{A_F},\quad\widetilde\psi=\iota_F\circ\psi.\]
Since $E_{A_F}(x)=x$ for every $x\in F$, we have
\[\bigl|\eta\bigl(\widetilde\psi(\widetilde\varphi(x))-x\bigr)\bigr|<\epsilon\quad(x\in F,\eta\in\Phi).\]
As $F,\Phi$ and $\epsilon$ are arbitrary, $A$ is semidiscrete and hence amenable. This is a contradiction. Since $A'\cap M^\omega$ is diffuse, there is a Haar unitary $u=(u_n)_\omega\in A'\cap M^\omega$ with $u_n\in\U(M)$ for every $n$. Let
\[B_1=W^*(A_0,u_1,u_2,\ldots).\]
Since $A_0$ is finitely generated, $B_1$ is countably generated and has separable predual. We construct inductively an increasing sequence $(B_j)_{j\geq1}$ of von Neumann subalgebras of $M$ with separable predual. Given $B_j$, choose a countable $\norm{\cdot}_2$-dense subset $X_j$ of $(B_j)_1$. Since $M$ is a type $\rm II_1$ factor, by \cite[Theorem 1.1]{WFY}, for each $x\in X_j$, there exist a unitary $v_{j,x}\in M$ and an integer $N_{j,x}\geq1$ such that
\begin{equation}\label{eq:finiteaverage}
 \frac1{N_{j,x}}\sum_{k=0}^{N_{j,x}-1}v_{j,x}^{-k}xv_{j,x}^k=\tau(x)1.
\end{equation}
Let
\[B_{j+1}=W^*(B_j\cup\{v_{j,x}:x\in X_j\}).\]
Since $X_j$ is countable, then $B_{j+1}$ also has separable predual. Let
\[M_0=\left(\bigcup_{j\geq1}B_j\right)''.\]
Then $M_0$ has separable predual and contains $A_0$ and every $u_n$. To prove that $M_0$ is a factor, let $c\in Z(M_0)$. For each $j$ and $x\in X_j$, $v_{j,x}\in \mathcal{U}(M_0)$ and hence $v_{j,x}c=cv_{j,x}$. By equation \eqref{eq:finiteaverage}, we have
\begin{equation}\label{eq:centraltrace}
 \tau(cx)=\frac1{N_{j,x}}\sum_{k=0}^{N_{j,x}-1}\tau\bigl(c\,v_{j,x}^{-k}xv_{j,x}^k\bigr)=\tau(c)\tau(x).
\end{equation}
By $\norm{\cdot}_2$-norm density, equality \eqref{eq:centraltrace} holds for every $x\in B_j$. Since $\bigcup_{j\geq1}B_j$ is ultraweakly dense in $M_0$ and both sides are normal linear functionals of $x$, equality~\eqref{eq:centraltrace} holds for every $x\in M_0$. Taking $x=c^*$, then
\[\nt{c-\tau(c)1}^2=\tau(cc^*)-|\tau(c)|^2=0.\]
Thus $Z(M_0)=\C1$. Since $M_0$ contains the nonamenable algebra $A_0$, then $M_0$ is a type $\rm II_1$ factor. At the same time, $M_0$ is solid. Indeed, if $D\subset M_0$ is diffuse, then $D'\cap M$ is amenable by solidity of $M$. The trace-preserving conditional expectation onto $M_0$ restricts to a conditional expectation from $D'\cap M$ onto $D'\cap M_0$, then $D'\cap M_0$ is amenable. Therefore, by Lemma \ref{thm: separable factor}, we have $M_0$ is $\omega$-solid. Since $u_n\in M_0$ for every $n$, the canonical inclusion $M_0^\omega\subset M^\omega$ identifies $u=(u_n)_\omega$ with a Haar unitary in $A_0'\cap M_0^\omega$. Thus $A_0'\cap M_0^\omega$ contains the unital diffuse von Neumann algebra $W^*(u)$ and is therefore diffuse. Since $M_0$ is $\omega$-solid, $A_0$ is amenable. This is a contradiction.
\end{proof}

The following result shows that $\omega$-solidity is independent of the choice of free ultrafilter on $\N$.
\begin{corollary}\label{cor:ultrafilter}
Let $M$ be a type $\rm II_1$ factor and let $\omega$ and $\nu$ be free ultrafilters on $\N$. Then $M$ is $\omega$-solid if and only if it is $\nu$-solid.
\end{corollary}
\begin{proof}
By Theorem~\ref{thm:factor}, each condition is equivalent to solidity of $M$.
\end{proof}

For type $\rm II_1$ factors with separable predual, the following statement was communicated by Popa to Ozawa and recorded in \cite[Proposition 7]{O04}. However, as pointed out in \cite[Introduction, footnote 1]{HR},
the proof of \cite[Proposition 7]{O04} requires the additional assumption $N_0=M$. As a consequence of Theorem~\ref{thm:factor}, we obtain the stated conclusion in \cite[Proposition 7]{O04} without assuming
that $M$ has separable predual.
\begin{corollary}\label{cor:popa}
Let $M$ be a type $\rm II_1$ factor and let $\omega$ be a free ultrafilter on $\N$. Suppose that $N_0\subset M$ is nonamenable and $N_0'\cap M^\omega$ is diffuse. Then there is a nonamenable $N_1\subset M$ such that $N_1'\cap M$ is diffuse.
\end{corollary}
\begin{proof}
By hypothesis, $M$ is not $\omega$-solid. By Theorem~\ref{thm:factor}, $M$ is not solid. Then there is a diffuse von Neumann subalgebra $A\subset M$ with $N_1=A'\cap M$ nonamenable. Since the finite von Neumann algebra $N_1'\cap M$ contains $A$, then $N_1'\cap M$ is diffuse.
\end{proof}

\begin{remark}
\emph{The equivalence of solidity and $\omega$-solidity for type~$\rm II_1$ factors follows immediately from Corollary~\ref{cor:popa}.
Indeed, suppose that $M$ is not $\omega$-solid. By Corollary~\ref{cor:popa}, there exists a nonamenable von Neumann subalgebra $N\subset M$ such that $A=N'\cap M$ is diffuse. Since $A'\cap M$ contains $N$ with expectation, $A'\cap M$ is nonamenable. Thus $M$ is not solid.}
\end{remark}

As a consequence of Theorem~\ref{thm:factor}, we also obtain the following closedness property of unitary orbits of embeddings into solid type $\mathrm{II}_1$ factors. Let $\Emb_\tau(P,M)$ denote the set of all normal unital injective $*$-homomorphisms $\pi:P\to M$ satisfying $\tau_M\circ\pi=\tau_P$. For $\pi\in\Emb_\tau(P,M)$, its unitary orbit is
\[
\mathcal O(\pi)
=\{\Ad(u)\circ\pi:u\in\mathcal U(M)\}.
\]

\begin{corollary}\label{cor:orbits}
Let $M$ and $P$ be type $\mathrm{II}_1$ factors with separable predual.
\begin{enumerate}
\renewcommand{\labelenumi}{(\roman{enumi})}
\item If $M$ is solid and $P$ is nonamenable, then every unitary orbit
in $\Emb_\tau(P,M)$ is closed. Equivalently, if
$\pi,\rho\in\Emb_\tau(P,M)$ and $(u_n)\subset\mathcal U(M)$ satisfy
\[
 \lim_{n\to\infty}\|u_n\pi(x)u_n^*-\rho(x)\|_2=0\qquad(x\in P),
\]
then $\rho=\Ad(u)\circ\pi$ for some $u\in\mathcal U(M)$.
\item If $P$ is amenable, then every unitary orbit in
$\Emb_\tau(P,M)$ is dense and none is closed.
\end{enumerate}
\end{corollary}
\begin{proof}
(i) Fix $\pi,\rho$ and $(u_n)$ as in the statement. Since $\pi(P)\subset M$ admits a trace-preserving conditional expectation and $P$ is nonamenable, $M$ is nonamenable. Let $\omega$ be a free ultrafilter on $\mathbb N$. By Theorem~\ref{thm:factor},
$M$ is $\omega$-solid. By \cite[Proposition~3.2]{HR}, $B=\mathbb M_2(M)$ is also $\omega$-solid. Moreover, $B$ is a nonamenable factor with separable
predual. Let
\[D=\{\operatorname{diag}(\rho(x),\pi(x)):x\in P\}\subset B.\]
Define the map $\Phi:P\longrightarrow B$ by
\[
\Phi(x)=
\begin{pmatrix}
\rho(x)&0\\
0&\pi(x)
\end{pmatrix}.
\]
Since $\pi$ and $\rho$ are normal unital $*$-homomorphisms, so is $\Phi$. Moreover, if $\Phi(x)=0$, then $\pi(x)=0$, and hence $x=0$ by injectivity of $\pi$. Then $\Phi$ is injective. By definition of $\Phi$, the range of $\Phi$ is $D$. Thus $\Phi$ is a normal unital $*$-isomorphism from $P$ onto $D$. In particular,
\[
Z(D)=\Phi(Z(P))=\Phi(\mathbb C1_P)=\mathbb C1_B,
\]
then $D$ is a factor. Since amenability is invariant under $*$-isomorphisms and $P$ is nonamenable, $D$ is nonamenable. Furthermore, define the map of the preduals $D_*\longrightarrow P_*$ by $\varphi\longmapsto\varphi\circ\Phi$, this is an isometric isomorphism. Since $P_*$ is separable, so is $D_*$. Equip $B=\mathbb M_2(M)$ with the normalized trace $\tau_B=\operatorname{tr}_2\otimes\tau_M$.
For every $x\in P$, we have
\[
\tau_B(\Phi(x))
=\frac12\bigl(\tau_M(\rho(x))+\tau_M(\pi(x))\bigr)
=\tau_P(x).
\]
Thus $D$ is a unital von Neumann subalgebra of the finite tracial algebra $(B,\tau_B)$ and the inclusion $D\subset B$ admits a faithful normal $\tau_B$-preserving conditional expectation. By
\cite[Proposition~3.3]{HR}, $D'\cap B^\omega$ is discrete. By \cite[Theorem 2.3]{HR}, we have 
\[
 D'\cap B^\omega=D'\cap B.
\]
Let $U=(u_n)_\omega\in\mathcal U(M^\omega)$. For every $x\in P$ satisfying $\lim_{n\to\infty}\|u_n\pi(x)u_n^*-\rho(x)\|_2=0$, then $\lim_{n\to\omega}\|u_n\pi(x)u_n^*-\rho(x)\|_2=0$. Therefore, 
\[
\begin{aligned}
\|U\pi(x)-\rho(x)U\|_{2,\tau_\omega}
&=\lim_{n\to\omega}
  \|u_n\pi(x)-\rho(x)u_n\|_{2,\tau_M}
=\lim_{n\to\omega}
  \|u_n\pi(x)u_n^*-\rho(x)\|_{2,\tau_M}
=0.
\end{aligned}
\]
Then $U\pi(x)=\rho(x)U$ for every $x\in P$. Under $B^\omega=M_2(M^\omega)$, let
\[
V=
\begin{pmatrix}
0&U\\
0&0
\end{pmatrix}.
\]
For every $x\in P$, we have
\[
V\Phi(x)
=
\begin{pmatrix}
0&U\pi(x)\\
0&0
\end{pmatrix}
=
\begin{pmatrix}
0&\rho(x)U\\
0&0
\end{pmatrix}
=\Phi(x)V.
\]
Therefore
\[
V\in D'\cap B^\omega=D'\cap B.
\]
In particular, $V$ belongs to the diagonal copy of $B$. Comparing the $(1,2)$-entries, we have $U=\widehat u$ for some $u\in M$. Since $U$ is unitary,
\[
\widehat{u^*u}=U^*U=1,
\qquad
\widehat{uu^*}=UU^*=1.
\]
The diagonal embedding $M\to M^\omega$ is injective, so $u^*u=uu^*=1$. Thus $u\in\mathcal U(M)$. Moreover, 
\[
u\pi(x)=\rho(x)u
\quad (x\in P).
\]
It follows that $\rho=\Ad(u)\circ\pi$. Finally, since $P$ has separable predual, we may choose a $\|\cdot\|_{2}$-dense sequence $(x_j)_{j\geq1}$ in $(P)_1$. For $\alpha,\beta\in\Emb_\tau(P,M)$, let
\[
d(\alpha,\beta)
=
\sum_{j=1}^{\infty}2^{-j}
\|\alpha(x_j)-\beta(x_j)\|_{2,\tau_M}.
\]
Then $d$ is a metric. Indeed, the embeddings preserve the $\|\cdot\|_2$-norm, and hence
\[
\|\alpha(x)-\beta(x)\|_{2,\tau_M}
\leq
2\|x-x_j\|_{2,\tau_P}
+
\|\alpha(x_j)-\beta(x_j)\|_{2,\tau_M}
\]
for every $x$ in $(P)_1$. Thus convergence on the sequence $(x_j)$ implies pointwise $\|\cdot\|_2$-norm convergence on $P$. Conversely, pointwise $\|\cdot\|_2$-norm convergence implies convergence in $d$, since each summand before multiplication by $2^{-j}$ is bounded by $2$. Since the pointwise $\|\cdot\|_2$-norm topology on $\Emb_\tau(P,M)$ is metrizable, the preceding sequential assertion implies that every unitary orbit is closed.

(ii) 
Since $P$ is an amenable type $\mathrm{II}_1$ factor with separable predual, by
\cite[Theorem~5.1]{Connes1976}, $P\cong\mathcal R$. Choose an increasing sequence $(F_n)_{n\geq 1}$ of unital full matrix subalgebras of $P$ such that
$\bigcup_{n\geq 1}F_n$ is $\|\cdot\|_{2,\tau_P}$-dense in $P$. We first prove that every unitary orbit is dense. Fix $\pi,\rho\in\Emb_\tau(P,M)$.
For each $n$, we claim that there exists a unitary $u_n\in\mathcal U(M)$ such that
\[
u_n\pi(y)u_n^*=\rho(y)
\quad (y\in F_n).
\]
To prove this,  we write $F_n\cong M_{k_n}(\mathbb C)$ and choose matrix units
$(e_{ij})_{1\leq i,j\leq k_n}$ for $F_n$.
Let
\[
a_{ij}=\pi(e_{ij}),
\quad
b_{ij}=\rho(e_{ij}).
\]
Since $\pi$ and $\rho$ preserve the normalized traces,
\[
\tau_M(a_{11})=\tau_M(b_{11})=\frac{1}{k_n}.
\]
As $M$ is a finite factor, the projections $a_{11}$ and $b_{11}$ are equivalent. Therefore there exists a partial isometry $v_n\in M$ such that $v_n^*v_n=a_{11}$ and $v_nv_n^*=b_{11}$. Define
\[
u_n=\sum_{i=1}^{k_n}b_{i1}v_na_{1i}.
\]
Then
\[
\begin{aligned}
u_n^*u_n
&=\sum_{i,j=1}^{k_n}
  a_{i1}v_n^*b_{1i}b_{j1}v_na_{1j}
=\sum_{i=1}^{k_n}
  a_{i1}v_n^*b_{11}v_na_{1i}
=\sum_{i=1}^{k_n}a_{ii}
=1.
\end{aligned}
\]
Similarly,
\[
u_nu_n^*
=\sum_{i=1}^{k_n}
  b_{i1}v_na_{11}v_n^*b_{1i}
=\sum_{i=1}^{k_n}b_{ii}
=1.
\]
Thus $u_n$ is unitary. Moreover, for
$1\leq r,s\leq k_n$, $u_na_{rs}=b_{r1}v_na_{1s}=b_{rs}u_n$. It follows that
\[
u_n\pi(y)u_n^*=\rho(y)
\quad (y\in F_n),
\]
as claimed. We now show that $\operatorname{Ad}(u_n)\circ\pi\to\rho$ pointwise in $\|\cdot\|_{2,\tau_M}$. Fix $x\in P$ and $\varepsilon>0$. By the density of $\bigcup_n F_n$, there exist $N\geq 1$ and $y\in F_N$ such that
\[
\|x-y\|_{2,\tau_P}<\frac{\epsilon}{2}.
\]
For every $n\geq N$, we have $y\in F_n$ and hence $u_n\pi(y)u_n^*=\rho(y)$.
Since $\pi$ and $\rho$ preserve the $\|\cdot\|_2$-norm, we have
\[
\begin{aligned}
\|u_n\pi(x)u_n^*-\rho(x)\|_{2,\tau_M}
&\leq
\|u_n\pi(x-y)u_n^*\|_{2,\tau_M}
+\|\rho(y-x)\|_{2,\tau_M}
=2\|x-y\|_{2,\tau_P}
<\epsilon.
\end{aligned}
\]
Consequently,
\[
\lim_{n\to\infty}
\|u_n\pi(x)u_n^*-\rho(x)\|_{2,\tau_M}=0
\quad (x\in P).
\]
Since $\rho$ was arbitrary, the unitary orbit
\[
\mathcal O(\pi)
=
\{\operatorname{Ad}(u)\circ\pi:
  u\in\mathcal U(M)\}
\]
is dense in $\Emb_\tau(P,M)$. We next prove that there are at least two distinct unitary orbits. Since $M$ is a type $\mathrm{II}_1$ factor with separable predual, by \cite[ Theorem~13.2.3]{SS}, it contains a unital irreducible hyperfinite subfactor $\mathcal R_0$. Thus
\[
\mathcal R_0\cong\mathcal R,
\quad
\mathcal R_0'\cap M=\mathbb C1.
\]
Since
$\mathcal R\bar\otimes\mathcal R\cong\mathcal R$,
choose a normal unital $*$-isomorphism
\[
\theta:
\mathcal R\bar\otimes\mathcal R
\longrightarrow \mathcal R_0.
\]
Let
\[
\mathcal A=\theta(\mathcal R\otimes\mathbb C1),
\quad
\mathcal B=\theta(\mathbb C1\otimes\mathcal R).
\]
Then $\mathcal A$ and $\mathcal B$ are commuting unital subfactors of $\mathcal R_0$ and $\mathcal A\cong \mathcal B\cong\mathcal R$. In particular,
\[
 \mathcal B\subset  \mathcal A'\cap M,
\quad
 \mathcal B\ne\mathbb C1.
\]
As $P\cong\mathcal R$, there exist normal unital $*$-isomorphisms from $P$ onto $\mathcal R_0$ and $\mathcal A$. Composing these isomorphisms with the inclusions into $M$, we obtain embeddings
\[
\alpha,\beta:P\longrightarrow M
\]
such that
\[
\alpha(P)=\mathcal R_0,
\quad
\beta(P)=\mathcal A.
\]
The uniqueness of the normalized normal trace on a finite factor implies that both embeddings preserve the traces. Thus $\alpha,\beta\in\Emb_\tau(P,M)$ and
\[
\alpha(P)'\cap M=\mathbb C1,
\quad
\beta(P)'\cap M\supset  \mathcal B\ne\mathbb C1.
\]
If $\beta=\operatorname{Ad}(u)\circ\alpha$ for some
$u\in\mathcal U(M)$, then
\[
\beta(P)'\cap M
=
u\bigl(\alpha(P)'\cap M\bigr)u^*
=
\mathbb C1,
\]
a contradiction. Therefore $\alpha$ and $\beta$ belong to distinct unitary orbits. Finally, every unitary orbit is dense in $\Emb_\tau(P,M)$. If one of these orbits is closed, it would therefore equal the whole space. This implies that there is only one unitary orbit, a contradiction. Thus no unitary orbit is closed.
\end{proof}

Recall that the inclusion $P\subset M$ has weak spectral gap \cite[Remarks~2.2]{Popa2012} if for every $\epsilon>0$, there exist a nonempty finite set $F\subset\mathcal U(P)$ and $\delta>0$ such that $\max_{u\in F}\|[x,u]\|_2<\delta$ implies $\|x-E_{P'\cap M}(x)\|_2<\epsilon$ for every $x\in(M)_1$, that is, $ P'\cap M^\omega=(P'\cap M)^\omega$ for every free ultrafilter $\omega$ on $\mathbb N$.

\begin{corollary}\label{cor:gap}
Let $M$ be a solid type $\mathrm{II}_1$ factor with separable predual and let $P\subset M$ be a unital nonamenable subfactor. Then $P$ has weak spectral gap in $M$.
\end{corollary}
\begin{proof}
Let $\omega$ be a free ultrafilter on $\mathbb N$. The subfactor $P$ has separable predual and $P\subset M$ admits a faithful normal trace-preserving conditional expectation. Since amenability passes to expected von Neumann subalgebras and $P$ is nonamenable, $M$ is nonamenable. Consequently, neither $M$ nor $P$ has a nonzero amenable direct summand. By Theorem~\ref{thm:factor}, $M$ is $\omega$-solid. By \cite[Proposition~3.3]{HR},
$P'\cap M^\omega$ is discrete. By \cite[Theorem~2.3]{HR}, $P'\cap M^\omega=P'\cap M$. Under the canonical inclusions into $M^\omega$,
\[
P'\cap M
\subset (P'\cap M)^\omega
\subset P'\cap M^\omega
=P'\cap M.
\]
Thus $P'\cap M^\omega=(P'\cap M)^\omega$.
\end{proof}

Theorem~\ref{thm:irreducible} shows that every irreducible nonamenable subfactor of a solid type $\rm II_1$ factor with separable predual remains irreducible in the ambient ultrapower. We ask whether this property characterizes solidity among type $\rm II_1$ factors with separable predual.

Recall Popa's intertwining-by-bimodules criterion \cite[Theorem 2.1 and Corollary 2.3]{P06}.
\begin{theorem}\label{thm:intertwining}
Let $(M,\tau)$ be a tracial von Neumann algebra with separable predual, let $\mathcal B\subset M$ be a unital von Neumann subalgebra, and let $f\in M$ be a nonzero projection. Then, for a von Neumann algebra $\mathcal A\subset fMf$, the following are equivalent.
\begin{enumerate}
\item there is no sequence $\{u_n\}$ of unitary elements in $\mathcal A$ such that $\nt{E_B(b^*u_na)}\to0$ for every $a,b\in M$;

\item there exists an integer $n\geq1$, a projection $q\in M_n(\C)\otimes \mathcal B$, a nonzero partial isometry $v\in M_{1,n}(\C)\otimes fM$ and a normal unital $*$-homomorphism $\theta:\mathcal A\to q(M_n(\C)\otimes \mathcal B)q$ such that $v^*v\leq q$ and $xv=v\theta(x)$ for every $x\in \mathcal A$;
\end{enumerate}
\end{theorem}
If these equivalent conditions hold, we say that a corner of $\mathcal A$ embeds into $\mathcal B$ inside $M$, and write $\mathcal A\prec_M \mathcal B$.

The following lemma is a consequence of~\cite[Theorem 6.3]{I}.

\begin{lemma}\label{lem:ioana-free-product}
Let $(M_i,\tau_i)$, $i=1,2$, be tracial von Neumann algebras with separable predual and let
\[
(M,\tau)=(M_1,\tau_1)*(M_2,\tau_2).
\]
Let $p\in M$ be a nonzero projection and let $Q\subset pMp$ be a unital irreducible nonamenable subfactor. Suppose that
\[
Q\nprec_M M_i\quad(i=1,2).
\]
Then for every free ultrafilter $\omega$ on $\mathbb N$, we have
\[
Q'\cap(pMp)^\omega=\mathbb Cp.
\]
\end{lemma}
\begin{proof}
Let $N=\mathcal N_{pMp}(Q)''$. For each $i\in\{1,2\}$, since $Q\nprec_M M_i$, by Theorem~\ref{thm:intertwining}(1), there exists a sequence $(u_n)\subset\mathcal U(Q)$ such that
\[
\lim_{n\to\infty}
\|E_{M_i}(b^*u_na)\|_2=0
\quad(a,b\in M).
\]
Since $\mathcal U(Q)\subset\mathcal U(N)$, the same sequence shows that $N\nprec_M M_i$. Fix a free ultrafilter $\omega$ on $\mathbb N$. Apply~\cite[Theorem 6.3]{I} to $M=M_1*_{\mathbb C1}M_2$ and $Q\subset pMp$.
Since $N\nprec_M M_i$ for $i=1,2$, this excludes \cite[Theorem 6.3]{I}(2).
If \cite[Theorem 6.3]{I}(3) holds, there exists a nonzero projection $z\in\mathcal Z(Q'\cap pMp)$ such that $Qz$ is amenable relative to $\mathbb C1$ inside $M$. Since $Q\subset pMp$ is irreducible,
\[
Q'\cap pMp=\mathbb Cp.
\]
Hence the only nonzero projection in $\mathcal Z(Q'\cap pMp)$ is $p$ and then $Q$ is amenable relative to $\mathbb C1$ inside $M$. Thus $Q$ is amenable, contradicting the assumption on $Q$. Therefore \cite[Theorem 6.3]{I}(1) holds, and
\[
Q'\cap(pMp)^\omega
\subset p\bigl(M\vee(\mathbb C1)^\omega\bigr)p
=pMp.
\]
Consequently,
\[
\mathbb Cp
\subset Q'\cap(pMp)^\omega
\subset Q'\cap pMp
=\mathbb Cp,
\]
which proves the assertion.
\end{proof}

The following proposition gives a negative answer to the above question.
\begin{proposition}\label{prop:nonsolid-example}
Let $A=L^\infty([0,1])$ be equipped with the Lebesgue trace and let
\[
M=M_1*M_2,
\quad
M_1=L(\mathbb F_2)\bar\otimes A,
\quad
M_2=A.
\]
Then $M$ is a non-solid type $\mathrm{II}_1$ factor with separable predual.
For every nonzero projection $p\in M$, every unital irreducible nonamenable subfactor $Q\subset pMp$ and every free ultrafilter $\omega$ on $\mathbb N$, we have
\[
Q'\cap(pMp)^\omega=\mathbb Cp.
\]
\end{proposition}
\begin{proof}
Since $M_1$ is diffuse and $M_2\ne\mathbb C1$, by~\cite[Corollary 1.3]{CH}, $M$ is a factor. Since the free product trace is a faithful normal tracial state and $M$ contains the diffuse algebra $M_2$, $M$ is a type $\mathrm{II}_1$ factor.
Since both free product components have separable predual, so $M$ also has separable predual. Let $D=1\otimes A\subset M_1$.
Then $D$ is diffuse and
\[
L(\mathbb F_2)\otimes1\subset D'\cap M.
\]
This inclusion admits a trace-preserving conditional expectation.
If $D'\cap M$ is amenable, then $L(\F_2)$ is amenable. This is a contradiction.
Therefore, $D'\cap M$ is nonamenable and so $M$ is not solid. Let $p\in M$ be a nonzero projection and $Q\subset pMp$ a unital irreducible nonamenable subfactor. By Lemma~\ref{lem:ioana-free-product}, it suffices to prove that
\[
Q\nprec_M M_i\quad(i=1,2).
\]
Suppose that $Q\prec_M M_i$ for some $i\in\{1,2\}$. By Theorem~\ref{thm:intertwining}(2), there exist an integer $n\geq1$, a projection $e\in M_n(M_i)$, a normal unital $*$-homomorphism
\[
\theta:Q\longrightarrow eM_n(M_i)e,
\]
and a nonzero partial isometry $v\in pM_{1,n}(M)e$ such that
\[
xv=v\theta(x)\quad(x\in Q).
\]
The projection $vv^*$ belongs to $Q'\cap pMp$. Since the inclusion $Q\subset pMp$ is irreducible and $v\ne0$, we obtain
\[
vv^*=p.
\]
The homomorphism $\theta$ is faithful because $Q$ is a factor.
Moreover, $Q$ is diffuse and
\[
Q\subset pMp,
\quad
\theta(Q)\subset eM_n(M_i)e
\]
admit trace-preserving conditional expectations. Therefore, by~\cite[Proposition 2.7(2)]{HU16A}, we have
\[
q:=v^*v\in eM_n(M_i)e.
\]
Since $\mathcal Z(M_1)=1\otimes A$ and $\mathcal Z(M_2)=A$,
\[
\mathcal Z(M_n(M_i))
=1_n\otimes\mathcal Z(M_i)
\cong A
\]
is diffuse. Let $c$ be the central support of $q$ in $M_n(M_i)$. Choose a central projection $z$ with $0<z<c$. If $zq=0$, then $q\leq c-z<c$;
if $zq=q$, then $q\leq z<c$. These contradict the minimality of $c$. Therefore
\[
0<zq<q.
\]
Let $r=vzv^*=v(zq)v^*$. Since $v^*v=q$ and $vv^*=p$, $r$ is a projection satisfying $0<r<p$. Moreover, $z$ commutes with $\theta(Q)$, so
\[
xr
=v\theta(x)zv^*
=vz\theta(x)v^*
=rx
\quad(x\in Q).
\]
Thus $r\in Q'\cap pMp=\mathbb Cp$, contrary to
$0<r<p$.
Therefore $Q\nprec_M M_i$ for $i=1,2$. By Lemma~\ref{lem:ioana-free-product}, we have
\[
Q'\cap(pMp)^\omega=\mathbb Cp
\]
for every free ultrafilter $\omega$ on $\mathbb N$.
\end{proof}

\section{Semisolid and $\omega$-semisolid tracial von Neumann algebras}\label{sec:semi}

In this section, we first recall the following definitions about semisolidility and $\omega$-semisolidility.
\begin{definition}\cite[Definition 1.1]{O06}
Let $M$ be a finite von Neumann algebra. For every unital type $\rm II_1$ von Neumann subalgebra $Q\subset M$, if $Q'\cap M$ is amenable, then $M$ is semisolid.
\end{definition}

\begin{definition}\cite{HI}
A von Neumann algebra $M$ is said to be \emph{$\omega$-semisolid} if for any von Neumann subalgebra $N \subset  M$ with expectation such that the relative commutant $N'\cap M^\omega$ has no type I direct summand, we have $N$ is amenable. 
\end{definition}

The following lemmas are from \cite[Theorem~8.4.3(vi)]{KR} and \cite[Lemmas~1.4 and~1.5]{CETW}.
\begin{lemma}\label{lem:matrix}
Let $(M,\tau)$ be a tracial von Neumann algebra. 
\begin{enumerate}
\item Any two unital embeddings $\alpha,\beta:M_d(\C)\to M$ are unitarily conjugate.
\item $M$ has no nonzero type I direct summand if and only if it contains a unital normal copy of the hyperfinite $\rm II_1$ factor $\mathcal{R}$. 
\end{enumerate}
\end{lemma}
\begin{proof}
(1) Let $(e_{ij})_{i,j=1}^d$ be the matrix units of $M_d(\mathbb C)$ and let $a_{ij}=\alpha(e_{ij})$ and $b_{ij}=\beta(e_{ij})$. Denote by $T$ the normalized center-valued trace on $M$. Since the projections $a_{11},\ldots,a_{dd}$ are
mutually equivalent and sum to $1_M$, and likewise for $b_{11},\ldots,b_{dd}$, we have
\[
T(a_{11})=T(b_{11})=d^{-1}1_M.
\]
By \cite[Theorem~8.4.3(vi)]{KR}, there exists a partial isometry $v\in M$ such that $v^*v=a_{11}$ and $vv^*=b_{11}$. Define
\[
u=\sum_{i=1}^d b_{i1}v a_{1i}.
\]
Then
\[
u^*u=\sum_{i=1}^d a_{ii}=1_M,
\quad
uu^*=\sum_{i=1}^d b_{ii}=1_M,
\]
and
\[
ua_{ij}=b_{i1}v a_{1j}=b_{ij}u,\quad (1\leq i,j\leq d).
\]
Thus $u\in\mathcal U(M)$ and $\beta=\operatorname{Ad}(u)\circ\alpha$.

(2) Assume that $M$ has no nonzero type~I direct summand. Since $M$ is finite, it is a type~$\mathrm{II}_1$ von Neumann algebra. Set $F_0=\mathbb C1_M$. Suppose that $F_k\subset M$ is a unital subalgebra isomorphic to $M_{2^k}(\mathbb C)$. By \cite[Lemma~1.5]{CETW}, $F_k'\cap M$ is a type~$\mathrm{II}_1$ von Neumann subalgebra. By \cite[Lemma~1.4]{CETW}, there exists a unital embedding $M_2(\mathbb C)\to F_k'\cap M$. Denote its range by $B_k$. Let $F_{k+1}=F_k\vee B_k$. Choose matrix units
$(e_{ij})_{i,j=1}^{2^k}$ for $F_k$ and $(f_{rs})_{r,s=1}^2$ for $B_k$.
Since $B_k\subset F_k'\cap M$, 
\[
 g_{(i,r),(j,s)}=e_{ij}f_{rs}
\]
form a system of matrix units generating $F_{k+1}$. Hence
$F_{k+1}\cong M_{2^{k+1}}(\mathbb C)$. Moreover,
\[
e_{ij}=g_{(i,1),(j,1)}+g_{(i,2),(j,2)},
\]
so $F_k\subset F_{k+1}$ corresponds to $x\mapsto x\otimes 1_2$.
Since $\tau|_{F_k}$ is the normalized matrix trace for every $k$, these identifications induce a trace-preserving normal isomorphism
\[
    \left(\bigcup_{k\geq 0}F_k\right)''
    \cong
    \overline{\bigotimes}_{k=1}^{\infty}
    \bigl(M_2(\mathbb C),\operatorname{tr}_2\bigr)
    \cong \mathcal R.
\]
Therefore $M$ contains a unital normal copy of $\mathcal R$.

Conversely, suppose that $M$ contains a unital normal copy of $\mathcal R$.
Assume that $q\colon M\to F$ is a quotient map onto a nonzero
finite-dimensional $C^*$-algebra $F$. Choose $d\geq 1$ such that $d^2>\dim_{\mathbb C}F$. By \cite[Lemma~1.4]{CETW}, there is a unital subalgebra $B\subset \mathcal R$ isomorphic to $M_d(\mathbb C)$. Since $q(1_B)=1_F$ and $B$ is simple, the restriction $q|_B$ is injective. This gives
\[
    d^2=\dim_{\mathbb C}B\leq\dim_{\mathbb C}F,
\]
a contradiction. Then $M$ has no nonzero finite-dimensional quotient. By \cite[Proposition~1.3]{CETW}, $\pi_\tau(M)''$ is a type~$\mathrm{II}_1$ von Neumann subalgebra. Since $\tau$ is faithful and normal, $M\cong\pi_\tau(M)''$, so $M$ has no nonzero type~I direct summand.
\end{proof}

\begin{lemma}\label{lem:matrix-conjugacy}
Let $(M,\tau)$ be a tracial von Neumann algebra and $P\subset M$ a unital von Neumann subalgebra. Suppose that $\alpha_n:\mathbb M_d(\mathbb C)\to M$ are unital embeddings satisfying
\[
\lim_{n\to\infty}\|[x,\alpha_n(b)]\|_2=0
\qquad(x\in P,\ b\in \mathbb M_d(\mathbb C)).
\]
Then for every nonempty finite subset $F\subset P$ and every $\epsilon>0$, there exists $N\geq1$ such that, for all $m,n\geq N$, there is
$w\in\mathcal U(M)$ satisfying
\[
\max_{x\in F}\|[w,x]\|_2<\epsilon,
\quad
\sup_{b\in(M_d(\mathbb C))_1}
\|w\alpha_m(b)w^*-\alpha_n(b)\|_2<\epsilon.
\]
\end{lemma}
\begin{proof}

Assume that the conclusion is false for some nonempty finite subset $F\subset P$ and some $\epsilon>0$. For each $j\geq1$, choose $m_j,n_j\geq j$ such that
no $w\in\mathcal U(M)$ satisfies both required inequalities for $(m,n)=(m_j,n_j)$. Let $\omega$ be a free ultrafilter on $\mathbb N$ and
\[
K=P'\cap M^\omega.
\]
For any $b\in M_d(\mathbb C)$, define
\[
\beta(b)=(\alpha_{m_j}(b))_\omega,
\quad
\gamma(b)=(\alpha_{n_j}(b))_\omega.
\]
Since $m_j,n_j\to\infty$, $\|[x,\alpha_{n_j}(b)]\|_2\rightarrow0$ and $\|[x,\alpha_{m_j}(b)]\|_2\rightarrow0$. This implies that $\beta$ and $\gamma$ take values in $K$. They are unital $*$-homomorphisms and hence are injective. By Lemma~\ref{lem:matrix}(1), there exists $W\in\mathcal U(K)$ such that
\[
W\beta(b)W^*=\gamma(b)
\quad(b\in M_d(\mathbb C)).
\]
Choose a representative $W=(w_j)_\omega$ with $w_j\in\mathcal U(M)$. Since $W\in P'\cap M^\omega$,
\[
\lim_{j\to\omega}\max_{x\in F}\|[w_j,x]\|_2=0.
\]
Let $(e_{rs})_{r,s=1}^d$ be the standard matrix units of $M_d(\mathbb C)$. Then
\[
\lim_{j\to\omega}
\|w_j\alpha_{m_j}(e_{rs})w_j^*
       -\alpha_{n_j}(e_{rs})\|_2=0
\qquad(1\leq r,s\leq d),
\]
and so
\[
\lim_{j\to\omega}
\sum_{r,s=1}^d
\|w_j\alpha_{m_j}(e_{rs})w_j^*
       -\alpha_{n_j}(e_{rs})\|_2=0.
\]
Consequently, there exists $j$ such that
\[
\max_{x\in F}\|[w_j,x]\|_2<\epsilon
\]
and
\[
\sum_{r,s=1}^d
\|w_j\alpha_{m_j}(e_{rs})w_j^*
       -\alpha_{n_j}(e_{rs})\|_2<\epsilon.
\]
For any $b=\sum_{r,s=1}^d b_{rs}e_{rs}\in(M_d(\mathbb C))_1$, we have $|b_{rs}|\leq1$. Therefore
\[
\begin{aligned}
&\sup_{b\in(M_d(\mathbb C))_1}
\|w_j\alpha_{m_j}(b)w_j^*-\alpha_{n_j}(b)\|_2
\leq
\sum_{r,s=1}^d
\|w_j\alpha_{m_j}(e_{rs})w_j^*
       -\alpha_{n_j}(e_{rs})\|_2
<\epsilon.
\end{aligned}
\]
Thus $w_j$ satisfies both required inequalities, contrary to the choice of $m_j,n_j$.

\end{proof}

\begin{lemma}\label{lem:commuting}
Let $(M,\tau)$ be a type $\rm II_1$ von Neumann algebra and let $P\subset M$ be a unital von Neumann subalgebra with separable predual, and let $\omega$
be a free ultrafilter on $\mathbb N$. If $P'\cap M^\omega$ contains a unital normal copy of $\mathcal{R}$, there are unital normal trace-preserving embeddings
\[\pi:P\to M,\quad\rho:\mathcal{R}\to M\]
whose ranges commute.
\end{lemma}
\begin{proof}
Since $P$ has separable predual, choose a
$\|\cdot\|_2$-dense sequence $(x_i)_{i\geq1}$ in $(P)_1$.
Write
\[
\mathcal{R}=\overline{\bigcup_{n\geq1}D_n}^{\mathrm{SOT}},
\]
where $D_n\cong \mathbb M_{2^n}(\mathbb C)$ and $D_n\subset D_{n+1}$ are unital subalgebras. Let $\tau_\mathcal{R}$ denote the normalized trace on $\mathcal{R}$. By Lemma~\ref{lem:matrix}(2), there is a unital normal
embedding $\rho_0:\mathcal{R}\to M$. Since $\mathcal{R}$ has a unique normalized normal trace, $\rho_0$ is trace-preserving.
Let
\[
\theta:\mathcal{R}\to P'\cap M^\omega
\]
be the given unital normal embedding. For each $n\geq1$, by Lemma~\ref{lem:matrix}(1), there exists a unitary $W_n\in M^\omega$ such that
\[
W_n\rho_0(b)W_n^*=\theta(b)
\qquad(b\in D_n),
\]
where $M$ is identified with its diagonal copy in $M^\omega$. Write $W_n=(w_{n,j})_\omega$ with $w_{n,j}\in\mathcal U(M)$. Put $d_n=2^n$ and fix matrix units
$(e_{rs}^{(n)})_{r,s=1}^{d_n}$ for $D_n$.
Since $\theta(D_n)$ commutes with $P$, we have
\[
\lim_{j\to\omega}
\max_{1\le i\le n}
\sum_{r,s=1}^{d_n}
\bigl\|[x_i,w_{n,j}\rho_0(e_{rs}^{(n)})w_{n,j}^*]\bigr\|_2
=0.
\]
Choose $j(n)$ such that the expression inside the limit
is less than $2^{-n}$, and put
\[
a_n=w_{n,j(n)},\quad
\alpha_n=\operatorname{Ad}(a_n)\circ\rho_0.
\]
Every $b\in(D_n)_1$ can be written as
$b=\sum_{r,s=1}^{d_n}b_{rs}e_{rs}^{(n)}$
with $|b_{rs}|\le1$. Hence
\begin{equation}\label{ineq:11}
\max_{1\le i\le n}\sup_{b\in(D_n)_1}
\|[x_i,\alpha_n(b)]\|_2
\le
\max_{1\le i\le n}
\sum_{r,s=1}^{d_n}
\|[x_i,\alpha_n(e_{rs}^{(n)})]\|_2
<2^{-n}.
\end{equation}
By the density of $(x_i)_{i\geq1}$ and the algebras $D_n$ increase, we have
\[
\lim_{n\to\infty}\|[x,\alpha_n(b)]\|_2=0
\qquad
\left(x\in P,\ b\in\bigcup_{m\geq1}D_m\right).
\]
By Lemma~\ref{lem:matrix-conjugacy}, for every $k\geq1$, there exists $N_k\geq1$ such that, for all $m,n\geq N_k$, there is $w\in\mathcal U(M)$ satisfying
\begin{equation}\label{eq:semimatch}
\max_{1\leq i\leq k}\|[w,x_i]\|_2<2^{-k},
\qquad
\sup_{b\in(D_k)_1}
\|w\alpha_m(b)w^*-\alpha_n(b)\|_2<2^{-k}.
\end{equation}
Choose strictly increasing indices $n_k$ with $n_k\geq\max\{k,N_k\}$. Applying \eqref{eq:semimatch} to $(m,n)=(n_{k+1},n_k)$, choose a corresponding unitary $w_k\in\mathcal U(M)$. Define
\[
v_1=1,\qquad v_{k+1}=v_kw_k.
\]
For each $k\geq1$, define $\pi_k:P\to M$ and $\rho_k:\mathcal R\to M$
by
\[
\pi_k(x)=v_kxv_k^*
\qquad(x\in P)
\]
and
\[
\rho_k(b)=v_k\alpha_{n_k}(b)v_k^*
\qquad(b\in \mathcal R).
\]
Then $\pi_k$ and $\rho_k$ are unital normal trace-preserving embeddings. By \eqref{eq:semimatch}, we have
\[
\|\pi_{k+1}(x_i)-\pi_k(x_i)\|_2
=\|[w_k,x_i]\|_2<2^{-k}
\quad(1\leq i\leq k)
\]
and
\[
\begin{aligned}
\|\rho_{k+1}(b)-\rho_k(b)\|_2
&=\|w_k\alpha_{n_{k+1}}(b)w_k^*
      -\alpha_{n_k}(b)\|_2<2^{-k}
\quad(b\in(D_k)_1).
\end{aligned}
\]
Since $\sum_{k\geq1}2^{-k}<\infty$, the sequence $(\pi_k(x_i))_k$ is Cauchy in $L^2(M)$ for each fixed $i$. Likewise, $(\rho_k(b))_k$ is Cauchy in $L^2(M)$ for every $b\in\bigcup_mD_m$. Next, we show that $(\pi_k(x))_k$ is Cauchy in $L^2(M)$ for every $x\in P$. Let $x\in(P)_1$ and $\varepsilon>0$. Choose $i$ such that $\|x-x_i\|_2<\varepsilon/4$. Since $(\pi_k(x_i))_k$ is Cauchy, there exists $N$ such that, for $l,k\geq N$,
\[
\|\pi_l(x_i)-\pi_k(x_i)\|_2<\epsilon/2.
\]
For such $l$ and $k$, we have
\[
\begin{aligned}
\|\pi_l(x)-\pi_k(x)\|_2
&\leq
\|\pi_l(x)-\pi_l(x_i)\|_2
+\|\pi_l(x_i)-\pi_k(x_i)\|_2
+\|\pi_k(x_i)-\pi_k(x)\|_2\\
&=2\|x-x_i\|_2
+\|\pi_l(x_i)-\pi_k(x_i)\|_2
<\epsilon.
\end{aligned}
\]
Thus $(\pi_k(x))_k$ is Cauchy for every $x\in(P)_1$, and hence, by scaling, for every $x\in P$. Similarly, let $b\in(\mathcal{R})_1$ and $\epsilon>0$. Since $\bigcup_m(D_m)_1$ is $\|\cdot\|_2$-dense in $(\mathcal{R})_1$, choose $c\in\bigcup_m(D_m)_1$ such that $\|b-c\|_2<\epsilon/4$. The sequence $(\rho_k(c))_k$ is Cauchy. Since each $\rho_k$ preserves the $2$-norm,
for all sufficiently large $l,k$ we have
\[
\begin{aligned}
\|\rho_l(b)-\rho_k(b)\|_2
&\leq
2\|b-c\|_2+\|\rho_l(c)-\rho_k(c)\|_2
<\epsilon.
\end{aligned}
\]
Therefore $(\rho_k(b))_k$ is Cauchy for every $b\in(\mathcal{R})_1$, and hence for every $b\in \mathcal{R}$. Define
\[
\pi(x)=\lim_{k\to\infty}\pi_k(x)
\quad(x\in P)
\]
and
\[
\rho(b)=\lim_{k\to\infty}\rho_k(b)
\quad(b\in \mathcal{R}),
\]
where the limits are taken in $L^2(M)$. Since
\[
\|\pi_k(x)\|=\|x\|,
\quad
\|\rho_k(b)\|=\|b\|,
\]
by the $\|\cdot\|_2$-norm completeness of $(M)_1$, it follows that
$\pi(x),\rho(b)\in M$ with
\[
\|\pi(x)\|\leq\|x\|,
\quad
\|\rho(b)\|\leq\|b\|.
\]
If $a_k\to a$ and $b_k\to b$ in $\|\cdot\|_2$-norm, with both sequences uniformly bounded in operator norm, then
\[
\|a_kb_k-ab\|_2
\leq
\|a_k\|\|b_k-b\|_2
+\|a_k-a\|_2\|b\|
\longrightarrow0.
\]
Moreover,
\[
\|a_k^*-a^*\|_2=\|a_k-a\|_2.
\]
Thus, for all $x,y\in P$ and $b,c\in \mathcal R$, we have
\[
\begin{aligned}
\pi(xy)
&=\lim_{k\to\infty}\pi_k(x)\pi_k(y)
=\pi(x)\pi(y),\\
\pi(x^*)
&=\lim_{k\to\infty}\pi_k(x)^*
=\pi(x)^*,\\
\rho(bc)
&=\lim_{k\to\infty}\rho_k(b)\rho_k(c)
=\rho(b)\rho(c),\\
\rho(b^*)
&=\lim_{k\to\infty}\rho_k(b)^*
=\rho(b)^*.
\end{aligned}
\]
Then $\pi$ and $\rho$ are unital $*$-homomorphisms. Since $|\tau(a)|\leq\|a\|_2$, for every $x\in P$ and $b\in \mathcal{R}$, we have
\[
\tau(\pi(x))
=\lim_{k\to\infty}\tau(\pi_k(x))
=\tau(x)
\]
and
\[
\tau(\rho(b))
=\lim_{k\to\infty}\tau(\rho_k(b))
=\tau_\mathcal{R}(b).
\]
Consequently,
\[
\|\pi(x)\|_2^2
=\tau(\pi(x^*x))
=\tau(x^*x)
=\|x\|_2^2,
\]
and
\[
\|\rho(b)\|_2^2
=\tau(\rho(b^*b))
=\tau_R(b^*b)
=\|b\|_2^2.
\]
Therefore $\pi$ and $\rho$ are injective. To prove that $\pi$ is normal, let $0\leq x_\lambda\uparrow x$ in $P$ and put $y=\sup_\lambda\pi(x_\lambda)$.
Then $y\leq\pi(x)$. By normality of $\tau$, we have
\[
\begin{aligned}
\tau(y)
&=\sup_\lambda\tau(\pi(x_\lambda))
=\sup_\lambda\tau(x_\lambda)=\tau(x)=\tau(\pi(x)).
\end{aligned}
\]
Since $\pi(x)-y\geq0$ and $\tau$ is faithful, we have $y=\pi(x)$. Thus $\pi$ is normal. The same argument, using $\tau_\mathcal{R}$ on $\mathcal{R}$ and $\tau$ on $M$, shows that $\rho$ is normal. Finally, fix $i,m\geq1$ and $b\in(D_m)_1$.
For $k\geq\max\{i,m\}$, we have $n_k\geq k$, so
\[
\begin{aligned}
\|[\pi_k(x_i),\rho_k(b)]\|_2
&=\|[v_kx_iv_k^*,
       v_k\alpha_{n_k}(b)v_k^*]\|_2
=\|[x_i,\alpha_{n_k}(b)]\|_2
<2^{-n_k}.
\end{aligned}
\]
by inquality~(\ref{ineq:11}). Taking limits in the above inequality, we have
\[
[\pi(x_i),\rho(b)]=0.
\]
By the $\|\cdot\|_2$-density of $(x_i)_{i\geq1}$
in $(P)_1$ and of $\bigcup_m(D_m)_1$ in $(\mathcal{R})_1$,
we obtain
\[
[\pi(x),\rho(b)]=0
\qquad(x\in P,\ b\in R).
\]
Thus the ranges of $\pi$ and $\rho$ commute.
\end{proof}

\begin{theorem}\label{thm:semi}
Let $(M,\tau)$ be a tracial von Neumann algebra and $\omega$ be a free ultrafilter on $\N$. Then $M$ is semisolid if and only if $M$ is $\omega$-semisolid.
\end{theorem}
\begin{proof}
Suppose first that $M$ is $\omega$-semisolid. Let $Q\subset M$ be a unital type $\mathrm{II}_1$ von Neumann subalgebra and let $P=Q'\cap M$. By Lemma~\ref{lem:matrix}(2), $Q$ contains a unital normal copy of $\mathcal R$. Since
\[
Q\subset P'\cap M\subset P'\cap M^\omega,
\]
by Lemma~~\ref{lem:matrix}(2), we have $P'\cap M^\omega$ has no nonzero type I direct summand. Since $M$ is  $\omega$-semisolid, $P=Q'\cap M$ is amenable. Thus $M$ is semisolid.

Conversely, suppose that $M$ is semisolid and let $P\subset M$ be a unital von Neumann subalgebra such that
\[K=P'\cap M^\omega\]
has no nonzero type I direct summand. We first show that $M$ has no nonzero type I direct summand. By Lemma~\ref{lem:matrix}(2), let $\theta:\mathcal R\to K$ be a unital normal embedding. Suppose that $M$ has a nonzero type I direct summand.
Since $M$ is finite, there exist a nonzero projection $z\in\mathcal Z(M)$, an integer $d\ge1$ and an abelian von Neumann algebra $Z$ such that $zM\cong M_d(Z)$. With the trace normalized on the corner, we have
\[
zM^\omega\cong(zM)^\omega\cong M_d(Z^\omega).
\]
Since $z\in\mathcal Z(M^\omega)$, the map
\[
\theta_z:\mathcal R\to zM^\omega,
\quad
\theta_z(a)=z\theta(a),
\]
is a normal $*$-homomorphism satisfying $\theta_z(1)=z\ne0$. Its kernel is an ultraweakly closed ideal of the factor $\mathcal R$, so $\theta_z$ is injective.
Thus the type I algebra $zM^\omega$ contains a unital normal copy of $\mathcal R$, contradicting Lemma~\ref{lem:matrix}(2). Therefore $M$ has no nonzero type I direct summand. Since $M$ is finite,  $M$ is a type $\mathrm{II}_1$ von Neumann algebra. Moreover, assume that $P$ is nonamenable. By the argument in the proof of Theorem~\ref{thm:factor}, there exists a finitely generated unital nonamenable von Neumann subalgebra $P_0\subset P$. Thus $P_0$ has separable predual. Since
\[
P'\cap M^\omega\subset P_0'\cap M^\omega,
\]
$P_0'\cap M^\omega$ contains a unital normal copy of $\mathcal R$. By Lemma~\ref{lem:commuting}, there are unital normal trace-preserving embeddings
\[
\pi:P_0\to M,\quad \rho:\mathcal R\to M
\]
whose ranges commute. Since $M$ is semisolid, $\rho(\mathcal R)'\cap M$ is amenable. Since $\pi(P_0)\subseteq\rho(\mathcal R)'\cap M$ and the inclusion admits a trace-preserving conditional expectation, $\pi(P_0)$ is amenable.
This contradicts the nonamenability of $P_0$. Therefore $P$ is amenable and so $M$ is $\omega$-semisolid.

\end{proof}

The following consequence of Theorem~\ref{thm:semi} shows that $\omega$-semisolidity is independent of the choice of free ultrafilter.
\begin{corollary}\label{cor:semisolid-ultrafilter}
Let $(M,\tau)$ be a tracial von Neumann algebra and let $\omega$ and $\nu$ be free ultrafilters on $\N$. Then $M$ is $\omega$-semisolid if and only if it is $\nu$-semisolid.
\end{corollary}

\end{document}